\documentclass[11pt]{amsart}

\usepackage[a4paper,top=2cm,bottom=2cm,left=2.2cm,right=2.2cm]{geometry}
\usepackage{amsmath,amssymb,amsthm}
\usepackage{enumitem}
\usepackage{microtype}
\usepackage{graphicx}
\usepackage{float} 
\usepackage{color}
\usepackage{setspace}

\usepackage{tikz}
\usetikzlibrary{arrows.meta,decorations.markings}

\usepackage[
  colorlinks=true,
  linkcolor=blue,
  citecolor=blue,
  urlcolor=blue,
  bookmarks=true,
  bookmarksnumbered=true,
  unicode=true
]{hyperref}

\newtheorem{theorem}{Theorem}[section]
\newtheorem{proposition}[theorem]{Proposition}
\newtheorem{lemma}[theorem]{Lemma}
\newtheorem{corollary}[theorem]{Corollary}
\theoremstyle{remark}

\newcommand{\Ext}{\operatorname{Ext}}
\newcommand{\MF}{\mathcal{MF}}

\newcommand{\Q}{\mathcal{Q}_g}
\newcommand{\Th}{\mathrm{Th}}
\newcommand{\eps}{\varepsilon}
\newcommand{\del}{\delta}
\newcommand{\Mod}{\operatorname{Mod}}
\newcommand{\size}{\operatorname{size}}
\newcommand{\sys}{\operatorname{sys}}
\newcommand{\Area}{\operatorname{Area}}
\newcommand{\dd}{\operatorname{d}}
\newcommand{\M}{\mathcal{M}_g}
\newcommand{\QD}{\operatorname{Q}}
\newcommand{\Log}{\operatorname{Log}}
\title{The flat length of a simple closed curve on a fixed hyperbolic structure}

\author{Shenxing Zhang}
\address{Shenxing Zhang: School of Mathematics and Statistics, Nanjing University of Science and Technology, Nanjing, 210094, China} \email{52025145@njust.edu.cn}

\date{\today}
\begin{document}
\pagestyle{plain}

\maketitle

\setstretch{1.2}
\begin{abstract}
We study the flat length of an essential simple
closed curve on a given hyperbolic surface. 
For a closed hyperbolic surface $X$, let $\QD^1(X)$ be the space of unit area quadratic differentials . Let $\gamma$ be an essential simple
closed curve and $q\in \QD^1(X)$, denote its flat length by $\ell_q(\gamma)$.
In the first part we study the mean value of $\ell_q(\gamma)$ on $\QD^1(X)$ equipped with the probability measure
induced by Thurston measure. It is showed the mean value is comparable to the square root of extremal length $\sqrt{\Ext_X(\gamma)}$.
 In the second part, we study the minimum flat length on the same fiber,
particularly for a hyperbolic systole of length $\varepsilon$.  We prove that the minimal length $f(\varepsilon)$ satisfies
$
  -\log f(\varepsilon)\asymp_g 1/\varepsilon
$
for all sufficiently small $\varepsilon>0$.
\end{abstract}

\section{Introduction}
\label{sec:introduction}

Let $S$ be a closed oriented surface of genus $g\geq2$, $\M$ be its moduli space of
hyperbolic structure. For some $X$, denote by $\QD(X)$ the space of quadratic differentials on $X$. Let $\Q$ be the moduli space of quadratic differentials $(X,q)$, where $X\in \M$ and $q\in \QD(X)$, $\Q$ is a bundle over $\M$ and $\QD(X)$ is the fiber over $X$.
Each marked hyperbolic surface $X$ carries its canonical hyperbolic metric
and, for every nonzero holomorphic quadratic differential $q$ on $X$,
a singular-flat metric $|q|$.

There have been many research to the two moduli spaces and their relations, which 
are mainly focus on the global properties. In this paper we are interested in how a
flat structure would be on a fixed hyperbolic structure, especially the flat length of a 
given simple closed curve.

Our motivation is to understand the relation of the two kinds of structures when some essential simple closed curve degenerates.
For an essential simple closed curve $\gamma$,
we denote its hyperbolic and flat lengths by $\ell_X(\gamma)$ and
$\ell_q(\gamma)$, respectively, which measure degeneration in different ways.
Hyperbolic lengths detect the approach to nodal surfaces, while flat lengths also depend
on the choice of $q$.  Understanding this dependence is a basic
step in comparing the geometry of Teichm\"uller space with that of the bundle
of quadratic differentials.

We consider two complementary problems on the fiber
$\QD^1(X)=\{q\in\QD(X):A(q)=1\}$, where $A(q)=\int_X|q|$.  The first is the
mean flat length of $\ell_q(\gamma)$ on a fixed $\QD^1(X)$, normalized by Thurston measure.  The second
is the minimum flat length $m_X(\gamma)$ on that same fiber, particularly when
$\gamma$ is a hyperbolic systole.  The two problems separate fiberwise average
behavior from extremal degeneration and lead to very different scales.

\subsection*{Related work}
The relation between hyperbolic, extremal, and flat lengths has several
well-developed foundations.
Kerckhoff's variational formula and Maskit's comparison provide the basic
bridge between hyperbolic, extremal, and flat lengths
\cite{Kerckhoff1980,maskit}.  Minsky's work on harmonic maps, collar
decompositions, and product regions gives detailed length estimates near the
boundary of Teichm\"uller space \cite{Minsky1992,Minsky1996}.
Duchin--Leininger--Rafi studied flat length spectra and degeneration and
established the angular formula used in our first part
\cite{DuchinLeiningerRafi2010}.

The thick--thin description of quadratic differentials was developed by Rafi
\cite{rafi-thickthin}.  Together with the short-curve estimates of Rafi and
Eskin--Mirzakhani--Rafi, it describes short extremal-length curves through
flat cylinders and expanding annuli \cite{rafi2005,rafi-hyperbolicity,emr}.  Their
size--radius relations are the geometric input for our lower bound.  On the
other hand, Jenkins--Strebel differentials provide extremal annuli for simple
closed curves \cite{strebel}.  

For the measure-theoretic problem, the Hubbard--Masur homeomorphism identifies
quadratic differentials on $X$ with measured foliations and relates flat area
to extremal length \cite{HubbardMasur1979}.  Thurston's symplectic volume is
Lebesgue measure in standard Dehn--Thurston or train-track coordinates
\cite{FLP1979,PennerHarer1992}.  Dumas's results provide the rotational
invariance and finiteness properties used below \cite{Dumas2015}.
Mirzakhani's counting theory gives a broader framework for relations between
curves, measured laminations, and moduli-space volumes
\cite{Mirzakhani2008}.  Our first part concerns a different but related
quantity: a fiberwise first moment on a fixed $X$, rather than a global
counting asymptotic.
\subsection{Main results}

\subsection*{The mean flat length on a fixed surface}

Write
\[
  E=\Ext_X(\gamma),\qquad D=6g-6,
\]
where $\Ext_X(\gamma)$ is the extremal length of an essential simple closed curve
 $\gamma$ on a hyperbolic surface $X$. 
Let $V_X(q)=\nu_q$ be the vertical foliation of $q$, with
transverse measure $|\Re\sqrt q|$.  Set
\begin{equation}\label{eq:area-ext}
  A(q)=\Ext_X(\nu_q),\qquad V_X(sq)=s^{1/2}V_X(q)\quad(s\geq0).
\end{equation}

By Hubbard--Masur \cite{HubbardMasur1979}, $V_X(q)$ is a homeomorphism from $\QD(X)$
to the space of measured foliations $\MF(S)$, satisfying $\Ext_X(V_X(q))=A(q)$.
Thus, for a measured foliation $\lambda$ and $q(X,\lambda)=V_X^{-1}(\lambda)$,
\[
  q(X,s\lambda)=s^2q(X,\lambda),\qquad
  \Ext_X(s\lambda)=s^2\Ext_X(\lambda),\qquad
  \ell_{q(X,s\lambda)}(\gamma)=s\ell_{q(X,\lambda)}(\gamma).
\]
Define
\[
  K_X=\{\lambda\in\MF(S):\Ext_X(\lambda)\leq1\},\qquad
  \Sigma_X=\{\lambda:\Ext_X(\lambda)=1\}.
\]
For $B\subset\Sigma_X$, the finite cone measure is
\begin{equation}\label{eq:cone-measure}
  \nu_X^1(B)=\mu_\Th\{ru:0<r\leq1,\ u\in B\},
\end{equation}
and its total mass $\Lambda_g=\mu_\Th(K_X)$ is independent of $X$
\cite[Theorem~5.10]{Dumas2015}.

For $\lambda\in K_X$, denote $i(\gamma,\lambda)$ the intersection number of $\gamma$
and $\lambda$,
we will use the relation between the two cone integrals
\[
  I_\ell=\int_{K_X}\ell_{q(X,\lambda)}(\gamma)\dd\mu_\Th(\lambda),
  \qquad
  I_i=\int_{K_X}i(\gamma,\lambda)\dd\mu_\Th(\lambda).
\]

\begin{theorem}[Mean value of flat length]
\label{thm:mean-length}
We have
$$I_\ell=(\pi/2)I_i$$
And there are $c'_g,C'_g>0$ and $\eps_g>0$ depending only on $g$ such that if
$\ell_X(\gamma)\leq\eps_g$, then
\[
  c'_g\sqrt E\leq I_i\leq C'_g\sqrt E.
\]
Moreover,
\[
  \int_{\QD^1(X)}\ell_q(\gamma)\dd\nu_X^1(q)
  =\frac{D+1}{D}I_\ell
  =\frac{\pi(D+1)}{2D}I_i.
\]
In particular,
\[
  \frac1{\Lambda_g}\int_{\QD^1(X)}\ell_q(\gamma)\dd\nu_X^1(q)
  \asymp_g\sqrt E\asymp_g\sqrt{\ell_X(\gamma)}.
\]
\end{theorem}

The proof mainly estimates slabs in the full area cone and then passes to the
unit-area slice by polar integration.  These arguments prove first-moment
asymptotics and unit-area tail bounds, but not narrow unit-area length-shell
estimates.

\subsection*{The flat length of systole }

For the second problem, we work with marked surfaces, so that the homotopy
class of $\gamma$ is defined on each $X$.   

There is an apparent upper bound for the maximal length of $\ell_q(\gamma)$
following immediately from the definition of extremal length and
Maskit's comparison:
\begin{equation}
\label{eq:flat-ext}
  \ell_q(\gamma)^2\leq A(q)\Ext_X(\gamma)=\Ext_X(\gamma),
\end{equation}
\begin{equation}
\label{eq:maskit}
  \frac{\ell_X(\gamma)}{\pi}
  \leq\Ext_X(\gamma)
  \leq\ell_X(\gamma)e^{\ell_X(\gamma)}.
\end{equation}
In particular, $\Ext_X(\gamma)\sim\ell_X(\gamma)/\pi$ as
$\ell_X(\gamma)\to0$, and $f(\eps)\leq C_g\sqrt\eps$.

In the second part we consider the minimal length,
define
\[
  m_X(\gamma)=\min_{q\in\QD^1(X)}\ell_q(\gamma).
\]
For the hyperbolic systole,
define $f(\eps)$ to be the infimum of $m_X(\gamma)$ over all marked pairs
$(X,\gamma)$ with $\ell_X(\gamma)=\sys(X)=\eps$. 

For general $\gamma$, we also need control the hyperbolic length of the other disjoint
curves.  Let $s_\perp(X,\gamma)$ be the minimum of $\ell_X(\beta)$ over
essential simple closed curves $\beta$ not homotopic to $\gamma$ with
$i(\beta,\gamma)=0$.  For $\eta>0$, define $F_{\geq}(\eps,\eta)$ to be the
infimum of $m_X(\gamma)$ over
\[
  \ell_X(\gamma)=\eps,\qquad s_\perp(X,\gamma)\geq\eta.
\]
For fixed $\eps$, the function $F_{\geq}(\eps,\eta)$ is nondecreasing in
$\eta$.  Generally $F_{\geq}(\eps,\eps)\leq f(\eps)$, since if $\ell_X(\gamma)=\sys(X)=\eps$, there must have $s_\perp(X,\gamma)\geq\eps$.
But the collar lemma shows that, for small $\eps=\eta$, $\gamma$
become the systole and the corresponding systole diagonal function
$F_{\geq}(\eps,\eps)$ becomes $f(\eps)$. Then we have an estimate, where $\tau_0$ is a 
fixed constant small enough.

\begin{theorem}[Flat length estimate of a systole]
\label{thm:systole}
There are constants $a_g,b_g,C_g>0$, depending only on $g$, such that for
every sufficiently small $\eps$, $\tau_0\geq \eps>0$, and every $\eta>0$ 
\begin{equation}
\label{eq:two-parameter-bound}
  a_g e^{-b_g(1/\eps+1/\eta)}
  \leq F_{\geq}(\eps,\eta)\leq e^{-c/\eps}.
\end{equation}
where $c>0$ is an absolute constant .
In particular, after renaming the constants in the exponent,
\begin{equation}
\label{eq:main}
  a_g e^{-b_g/\eps}\leq f(\eps)\leq e^{-c/\eps} .
\end{equation}
Consequently, $-\log f(\eps)\asymp_g1/\eps$.
\end{theorem}

The exponential upper bound is a corollary of a precise
statement as in Proposition~\ref{prop:fourier-upper}:
for a general essential simple closed curve $\gamma$
with $E=\Ext_X(\gamma)\leq1$, there is $q\in\QD^1(X)$ with
\[
  \ell_q(\gamma)\leq A e^{-\pi/(2E)},
\]
where $A$ is absolute.  Then we have $m_X(\gamma)\leq A e^{-\pi/(2E)}$. 
So in fact we have the following corollary:
\begin{corollary}\label{bound of m}
Let
$$  \ell_X(\gamma)=\eps,\qquad s_\perp(X,\gamma)\geq\eta,$$
then we have
$$ a_g e^{-b_g(1/\eps+1/\eta)}\leq m_X(\gamma)\leq A e^{-c/(\eps)}$$
\end{corollary}

On the other hand, the Jenkins--Strebel
differential attains $\ell_q(\gamma)=\sqrt E$.  Since $\QD^1(X)$ is compact
and connected and $\ell_q(\gamma)$ is continuous, the full range on a fixed
fiber is the closed interval $[m_X(\gamma),\sqrt E]$.

The contrast between the two main results is the conceptual point of the
paper.  The normalized mean flat length on a fixed surface has scale
$\sqrt{\ell_X(\gamma)}$, whereas the minimum on the systole diagonal can be
exponentially small in $1/\ell_X(\gamma)$.  Mean fiberwise behavior and
extremal boundary degeneration are therefore governed by different
mechanisms.

\subsection*{Notation and organization}
We write $A\asymp_g B$ if $A/B$ is bounded above and below by positive
constants depending only on $g$, and $A\succ_g B$ if $A\geq c_gB$ for such a
constant.  Section~\ref{sec:background} recalls quadratic differentials,
annulus moduli, and extremal length.  Section~\ref{Mean value} proves the
intersection identities, cone-slab estimates, and first-moment asymptotics.
Section~\ref{Bound of curve} proves the systole lower bound.

\section{Background: quadratic differentials and length}
\label{sec:background}

\subsection{Quadratic differentials and singular-flat metrics}

Let $X$ be a closed Riemann surface of genus $g\geq2$.  A
\emph{holomorphic quadratic differential} $q$ on $X$ is a nonzero
holomorphic section of $K_X^{\otimes2}$.  Thus, in a local holomorphic
coordinate, $q=\phi(z)\,dz^2$ with $\phi$ holomorphic, and the local
expressions transform so that this $2$-tensor is well defined.  Since
$\deg K_X^{\otimes2}=4g-4$, the zeros of $q$ have total multiplicity
$4g-4$.  Standard references for the local and global geometry are
\cite{strebel} and \cite[Section~2.7]{emr}.

Away from a zero of $q$, there is a \emph{natural coordinate} $\zeta$,
obtained locally by integrating a square root of $q$, in which
$q=d\zeta^2$.  The associated singular-flat metric and area element are
\[
  ds_q=|\phi(z)|^{1/2}|dz|,
  \qquad
  dA_q=|\phi(z)|\,|dz|^2.
\]
We abbreviate the area element by $|q|$, so that
$A_q=\int_X|q|=\int_XdA_q$.  The metric is Euclidean in natural
coordinates.  A zero of order $m$ is a cone point of cone angle
$(m+2)\pi$; these are the only singularities of $ds_q$ on a closed
surface.  For $c\in\mathbb C^*$, the differential $cq$ has area
$|c|A_q$ and multiplies flat lengths by $|c|^{1/2}$.  Consequently, the
normalization $A_q=1$ can always be achieved without changing the
underlying conformal structure.

The \emph{horizontal} and \emph{vertical} directions of $q$ are the
tangent directions $v$ for which $q(v,v)>0$ and $q(v,v)<0$,
respectively.  In a natural coordinate they are the ordinary horizontal
and vertical directions.  The associated singular foliations are useful for describing cylinders
and measured foliations, although the main length estimates are formulated
directly in the metric $ds_q$.

\subsection{Flat geodesics, saddle connections, and cylinders}

The $q$-length $\ell_q(\gamma)$ is the infimum of the $ds_q$-lengths of
closed curves freely homotopic to $\gamma$.  A $q$-geodesic is a
Euclidean straight segment in every natural coordinate away from the
zeros of $q$.  At a zero, the incoming and outgoing subarcs of a
geodesic make angle at least $\pi$ on either side.  Every essential
closed curve has a $q$-geodesic representative.  Either this
representative is unique up to parametrization, or its representatives
foliate a maximal flat cylinder.  A \emph{saddle connection} is a
straight geodesic segment joining two zeros, possibly the same zero,
with no zero in its interior.  A non-cylinder geodesic representative
is in general a concatenation of saddle connections.  See
\cite{strebel}.

A \emph{flat cylinder} of circumference $\lambda>0$ and height $h>0$ is
an embedded cylinder isometric to
\begin{equation}
\label{eq:background-cylinder}
  (\mathbb R/\lambda\mathbb Z)\times(0,h).
\end{equation}
Its core geodesics have length $\lambda$, and
\begin{equation}
\label{eq:background-cylinder-area}
  \Area_q(C)=\lambda h,
  \qquad
  \Mod(C)=\frac h\lambda .
\end{equation}
When $h=0$, we regard the cylinder as degenerate.  These elementary
formulas explain \eqref{eq:flat-cylinder}.  In particular, a flat
cylinder provides both an area contribution and a modulus contribution;
an expanding annulus, defined below, has a different flat geometry.

\subsection{Hyperbolic uniformization and systoles}

Every closed Riemann surface $X$ of genus at least two has a unique
conformal complete hyperbolic metric of curvature $-1$.  We denote this
hyperbolic surface again by $X$.  Every essential closed curve has a
unique closed geodesic representative, whose length is
$\ell_X(\gamma)$.  The systole $\sys(X)$ is the minimum of these lengths
over essential simple closed curves.  A standard hyperbolic-geometry reference, including the collar lemma used
in the systole estimates, is \cite{buser}.

 Markings on Teichm\"uller space identify free
homotopy classes on different surfaces and allow us to regard
$\ell_X(\gamma)$ as a length function of $X$.  The systole is continuous on Teichm\"uller space: locally it is the
minimum of finitely many continuous geodesic-length functions.

\subsection{Conformal modulus and extremal length}

Every conformal annulus $A$ is conformally equivalent to a round annulus
$\{1<|z|<R\}$, uniquely up to inversion.  Its \emph{conformal modulus}
is
\begin{equation}
\label{eq:background-modulus}
  \Mod_X(A)=\frac{\ln R}{2\pi}.
\end{equation}
For the flat cylinder in \eqref{eq:background-cylinder}, this agrees
with $h/\lambda$.  For an essential simple closed curve $\alpha$, let
$A\sim\alpha$ denote an embedded conformal annulus in $X$ with core class
$\alpha$.  The extremal-annulus theorem \cite{strebel} gives
\begin{equation}
\label{eq:extremal-annulus}
  \Ext_X(\alpha)=\inf_{A\sim\alpha}\frac1{\Mod_X(A)},
  \qquad
  \frac1{\Ext_X(\alpha)}=\sup_{A\sim\alpha}\Mod_X(A).
\end{equation}
Thus every individual embedded annulus satisfies
$\Mod_X(A)\leq1/\Ext_X(\alpha)$; no disjointness or series law for several
annuli is needed for this inequality.

More generally, for a conformal metric $\rho=\rho(z)|dz|$, write
$A_\rho(X)$ for its area and $L_\rho(\gamma)$ for the infimum of the
$\rho$-lengths of representatives of $\gamma$.  The extremal length is defined by
\begin{equation}
\label{eq:background-kerckhoff}
  \Ext_X(\gamma)
  =\sup_\rho\frac{L_\rho(\gamma)^2}{A_\rho(X)}.
\end{equation}
Taking $\rho=ds_q$ gives the basic inequality \eqref{eq:flat-ext}.
Maskit's comparison \eqref{eq:maskit} then relates extremal length to
hyperbolic length.  

For a short curve $\alpha$, the maximal flat cylinder $F_\alpha$ has
flat height $f$ and core length $l=\ell_q(\alpha)$, and its modulus is
exactly $f/l$.  At both boundaries of a cylinder there are two \emph{expanding annulus}
 sharing a boundary with the cylinder.
An expanding annulus $E_\alpha$ is an annulus with equidistant
boundary components with nonzero curvature. The equidistant curves parallel to its inner
boundary become longer toward the outer boundary.  Its \emph{radius}
$e$ is the $q$-distance between its boundary components.  By Minsky's
estimate $\Mod_X(E_\alpha)\asymp_g\Log(e/l)$ .
Likewise, $E_\alpha$ need not be a Euclidean cylinder and need not lie
inside the chosen $q$-representative of an adjacent thick subsurface.

\section{The mean value of flat length}\label{Mean value}
In this section we will prove Theorem~\ref{thm:mean-length}, the estimate of the cone integral $I_\ell$.  The angular formula first converts it
to the intersection integral $I_i$.  We then estimate the Thurston measure of
the intersection slabs $\{\lambda:i(\gamma,\lambda)\in[t,t+\delta]\}$ and use
polar integration to pass to the unit-area slice.
\subsection{The angular formula and rotational invariance}

For $\theta\in\mathbb R/\pi\mathbb Z$, set
\[
  R_\theta q=e^{2i\theta}q,\qquad
  \nu_q^\theta=V_X(R_\theta q)=|\Re(e^{i\theta}\sqrt q)|,
\]
and define $\rho_X^\theta=V_X\circ R_\theta\circ V_X^{-1}$.  The following is
the angular length formula of \cite{DuchinLeiningerRafi2010}; we include
the computation because all subsequent integral identities depend on its
normalization.

\begin{lemma}[Lemma 7 of \cite{DuchinLeiningerRafi2010}]\label{lem:angular}
For every nonzero $q$ and every essential closed curve $\gamma$,
\begin{equation}\label{eq:angular}
  \ell_q(\gamma)=\frac12\int_0^\pi i(\gamma,\nu_q^\theta)\dd\theta.
\end{equation}
\end{lemma}

\begin{proof}
Choose a flat-geodesic representative and write it as a concatenation of
saddle connections $\gamma_1,\dots,\gamma_k$; for a cylinder curve, use a
closed regular geodesic or a cylinder boundary.  Let $r_j$ be the Euclidean
length of $\gamma_j$ and $\theta_j$ its direction.  Quasi-transversality of
the flat-geodesic representative gives
\[
\begin{aligned}
  i(\gamma,\nu_q^\theta)
  &=\sum_{j=1}^k\int_{\gamma_j}|\Re(e^{i\theta}\sqrt q)|\\
  &=\sum_{j=1}^k r_j|\cos(\theta+\theta_j)|.
\end{aligned}
\]
Since $\int_0^\pi|\cos(\theta+\theta_j)|\dd\theta=2$ and
$\ell_q(\gamma)=\sum_jr_j$, integration in $\theta$ proves
\eqref{eq:angular}.
\end{proof}

The key point is that the scalar action $q\mapsto e^{is}q$ preserves the relevant K\"ahler volume
on $\QD(X)$.  Through the Hubbard--Masur symplectomorphism, the induced action
on $\MF(S)$ preserves $\mu_\Th$; this is Dumas's Corollary~5.9
\cite{Dumas2015}.  It also preserves $\Ext_X$ , hence
preserves $K_X$, $\Sigma_X$, and $\nu_X^1$.  Moreover,
$\ell_{R_\theta q}(\gamma)=\ell_q(\gamma)$ because rotation does not change
$|q|$. Then we have

\begin{theorem}[From length integrals to intersection integrals]
\label{thm:integral-identity}
Write $m(\lambda)=i(\gamma,\lambda)$.  Then
\begin{align}
  \int_{K_X}\ell_{q(X,\lambda)}(\gamma)\dd\mu_\Th(\lambda)
  &=\frac\pi2\int_{K_X}m(\lambda)\dd\mu_\Th(\lambda),
  \label{eq:cone-identity}\\
  \int_{\QD^1(X)}\ell_q(\gamma)\dd\nu_X^1(q)
  &=\frac\pi2\int_{\QD^1(X)}m(\nu_q)\dd\nu_X^1(q).
  \label{eq:unit-identity}
\end{align}

\end{theorem}

\begin{proof}
 By Lemma~\ref{lem:angular}, Fubini's theorem, and invariance
under $\rho_X^\theta$,
\[
  \int_{K_X}\ell_{q(X,\lambda)}(\gamma)\dd\mu_\Th
  =\frac12\int_0^\pi\int_{K_X}m(\rho_X^\theta\lambda)
  \dd\mu_\Th(\lambda)\dd\theta
  =\frac\pi2\int_{K_X}m\dd\mu_\Th ,
\]
where the second equality is because of the invariance of $\mu_\Th$ and $K_X$ under rotation:
$$\int_{K_X}m(\rho_X^\theta\lambda) \dd\mu_\Th(\lambda)=\int_{\rho_X^\theta(K_X)}m(\lambda)
 (\rho_X^\theta)^* \dd\mu_\Th(\lambda).$$
The same computation on $\Sigma_X$, using invariance of $\nu_X^1$, proves
\eqref{eq:unit-identity}.
\end{proof}
\subsection{Dehn-Thurston coordinates and measure estimates}

We now assume that $\gamma$ is sufficiently short and choose a
Bers-bounded pants decomposition $\mathcal P=\{\alpha_1,\dots,\alpha_p\}$
containing $\gamma$ as $\alpha_1$, with $p=3g-3$.  Such a decomposition is
obtained by cutting along $\gamma$ and applying the bounded-boundary pants
decomposition theorem; its bound depends only on $g$ and the fixed shortness
threshold \cite{Bers1974}.  
Let
\[
  E_j=\Ext_X(\alpha_j),\qquad E_1=E,
\]
and let $(m_j,n_j)$ be the Dehn--Thurston coordinates, with
$m_j=i(\lambda,\alpha_j)$ the intersection number and $n_j$ the twisting number.  
The following extremal-length estimate is due to Minsky
\cite[Theorem~5.1 and equation~(4.3)]{Minsky1996}.
\begin{theorem}\label{prop:coordinate-comparison minsky}
Let $\mathcal P=\{\alpha_1,\dots,\alpha_p\}$ be a bounded pants decomposition
on $X$.  For every simple closed curve $\beta$ with Dehn--Thurston coordinates
$(m_j,n_j)$ in the fixed normalization,
\[
  \Ext_X(\beta)\asymp_g
  \max_{1\leq j\leq p}
  \left(\frac{m_j^2}{E_j}+n_j^2E_j\right).
\]
\end{theorem}
The comparison extends to measured foliations by continuity:
\begin{corollary}
\label{prop:coordinate-comparison}
There exists $C_M=C_M(g)\geq1$ such that, if
$\ell_X(\gamma)\leq\eps_g$, then for every $\lambda\in\MF(S)$,
\begin{equation}\label{eq:minsky-coordinates}
  C_M^{-1}\mathcal B_X(\lambda)\leq\Ext_X(\lambda)
  \leq C_M\mathcal B_X(\lambda),
  \qquad
  \mathcal B_X(\lambda):=\max_{1\leq j\leq p}
  \left(\frac{m_j^2}{E_j}+n_j^2E_j\right).
\end{equation}
\end{corollary}

\begin{proof}
By Theorem~\ref{prop:coordinate-comparison minsky} and quadratic scaling, the
comparison holds for all weighted simple closed curves.  Both sides of
\eqref{eq:minsky-coordinates} are continuous and scale quadratically under
$\lambda\mapsto s\lambda$.  Weighted simple closed curves are dense in
$\MF(S)$, and extremal length extends continuously \cite{Kerckhoff1980}; hence
the comparison extends to all measured foliations.



\end{proof}
Let $m(\lambda)=i(\gamma,\lambda)$.
Define
\[
  G(T)=\mu_\Th\{\lambda\in K_X:m(\lambda)\leq T\}.
\]
The coordinate comparison gives the following precise slab estimates.

\begin{theorem}[Cone-slab estimates]\label{thm:cone-slabs}
Under the hypotheses of Corollary~\ref{prop:coordinate-comparison}, there
are $C_g,c_g,\eta_g>0$ such that
\begin{equation}\label{eq:slab-upper}
  G(t+\del)-G(t)\leq C_g\frac{\del}{\sqrt E}
  \qquad(0\leq t<t+\del\leq\sqrt E),
\end{equation}
and
\begin{equation}\label{eq:slab-lower}
  G(t+\del)-G(t)\geq c_g\frac{\del}{\sqrt E}
  \qquad(0\leq t<t+\del\leq\eta_g\sqrt E).
\end{equation}
\end{theorem}

\begin{proof}
In Dehn--Thurston coordinates, every level set $\{m_1=t\}$ is a
coordinate hyperplane and hence has zero Thurston measure; this includes the
set $\{m_1=0\}$.  Thus open and closed interval conventions do not affect
the following volume estimates or the existence of atoms.

Put $A=\sqrt{C_M}$ and
$K_X(t,\delta)=\{\lambda\in K_X:t<m(\lambda)\leq t+\delta\}$.  Then
\[
  G(t+\del)-G(t)=\mu_\Th(K_X(t,\delta)).
\]

For any $\lambda\in K_X(t,\delta)$, since
$\Ext_X(\lambda)\leq1$, the lower comparison in
\eqref{eq:minsky-coordinates} gives
\[
 0\leq m_j\leq A\sqrt{E_j},\qquad |n_j|\leq A/\sqrt{E_j}.
\]
In Dehn--Thurston coordinates, $K_X(t,\delta)$ is contained in the box
\[
  \{(m_j,n_j):t<m_1\leq t+\delta;\
  0\leq m_j\leq A\sqrt{E_j}\ (j\geq2);\
  |n_j|\leq A/\sqrt{E_j}\ (1\leq j\leq p)\}.
\]
The volume of this box is
\[
  \del\,\frac{2A}{\sqrt E}
  \prod_{j=2}^p\bigl(A\sqrt{E_j}\bigr)
                 \bigl(2A/\sqrt{E_j}\bigr)
  =2^pA^{2p-1}\frac{\del}{\sqrt E}.
\]
Since $\mu_\Th$ is Lebesgue measure in these coordinates, the measure of the box
is a constant times of its Euclidean measure to make the covolume of the lattice of integral to be $1$, which depends only on $g$, 
 this proves
\eqref{eq:slab-upper} with some $C_g$.

For the lower bound, choose $\eta_g=(2C_M)^{-1/2}$.  Consider the subset determined
by
\[
  t<m_1<t+\del\leq \eta_g\sqrt E,\qquad |n_1|<\eta_g/\sqrt E,
\]
and, for $j\geq2$, by
\[
  0< m_j<\eta_g\sqrt{E_j},
  \qquad |n_j|<\eta_g/\sqrt{E_j}.
\]
Every $m_j$ is positive in this subset, so it lies in the interior of the
standard coordinate parameter space.  Each coordinate pair contributes at
most $\eta_g^2$ to each of its two terms, so
$\mathcal B_X\leq2\eta_g^2$ throughout the box.  The upper comparison in
\eqref{eq:minsky-coordinates} therefore gives
$\Ext_X(\cdot)\leq2C_M\eta_g^2=1$ in the box.  Its volume is
\[
  \del\,\frac{2\eta_g}{\sqrt E}
  \prod_{j=2}^p\left(\eta_g\sqrt{E_j}
               \frac{2\eta_g}{\sqrt{E_j}}\right)
  =2^p\eta_g^{2p-1}\frac{\del}{\sqrt E},
\]
which proves \eqref{eq:slab-lower} with some $c_g$.
\end{proof}

The interval estimates also give density bounds for the pushforward by the
intersection function:
\begin{corollary}
\label{cor:cone-density}
The pushforward of $\mathbf 1_{K_X}\mu_\Th$ by $m$ is absolutely continuous
on $[0,\sqrt E]$.  Its density $h_{X,\gamma}$ satisfies
\begin{equation}\label{eq:cone-density}
  h_{X,\gamma}(s)\leq C_g/\sqrt E\quad\text{a.e.},\qquad
  h_{X,\gamma}(s)\geq c_g/\sqrt E
  \quad\text{a.e. }s\in(0,\eta_g\sqrt E).
\end{equation}
\end{corollary}

\begin{proof}
The interval bound \eqref{eq:slab-upper} rules out atoms and, by covering a
Lebesgue-null set by intervals of arbitrarily small total length, shows
absolute continuity.  Differentiating the interval bounds then gives
\eqref{eq:cone-density}.
\end{proof}

The cone estimates also give the following unit-area tail bounds.
\begin{corollary}\label{cor:unit-tail}
For $0<T\leq\sqrt E$,
\begin{equation}\label{eq:unit-tail}
  \nu_X^1\{u:m(u)\leq T\}\leq C_g\frac{T}{\sqrt E},
  \qquad
  \nu_X^1\{q:\ell_q(\gamma)\leq T\}\leq C_g\frac{T}{\sqrt E},
\end{equation}
with the constant from Theorem~\ref{thm:cone-slabs}.
\end{corollary}

\begin{proof}
The cone over $\{u:m(u)<T\}$ is contained in
$\{\lambda\in K_X:m(\lambda)<T\}$, since $m(ru)=r\,m(u)<T$.  Taking Thurston
measure proves the first inequality.  The second follows from
$m(\nu_q)\leq\ell_q(\gamma)$.
\end{proof}
\subsection{Computation of the first moments}

The cone construction gives the following polar integration formula.

\begin{lemma}[Polar disintegration]\label{lem:polar}
For every integrable $f$ on $K_X$,
\begin{equation}\label{eq:polar}
  \int_{K_X}f(\lambda)\dd\mu_\Th(\lambda)
  =D\int_{\Sigma_X}\int_0^1 f(ru)r^{D-1}\dd r\dd\nu_X^1(u).
\end{equation}
Here $A(q(X,ru))=r^2$, whereas intersection numbers and flat lengths scale
by $r$.
\end{lemma}

\begin{proof}
For $B\subset\Sigma_X$ and $0<R\leq1$, scaling degree $D$ and
\eqref{eq:cone-measure} give
\[
  \mu_\Th\{ru:0<r\leq R,\ u\in B\}=R^D\nu_X^1(B).
\]
Differentiating in $R$ gives
$D R^{D-1}\dd R\dd\nu_X^1$, first for product measurable sets and then for
integrable functions by approximation.
\end{proof}

\begin{theorem}[Cone and unit-area first moments]
\label{thm:mean-inter}
Under the hypotheses of Corollary~\ref{prop:coordinate-comparison}, there are
$c'_g,C'_g>0$ such that
\begin{equation}\label{eq:intersection-moment}
  c'_g\sqrt E\leq I_i\leq C'_g\sqrt E.
\end{equation}
Moreover, if
\[
  J_i=\int_{\QD^1(X)}i(\gamma,\nu_q)\dd\nu_X^1(q),
  \qquad
  J_\ell=\int_{\QD^1(X)}\ell_q(\gamma)\dd\nu_X^1(q),
\]
then
\begin{equation}\label{eq:mean-exact}
  J_i=\frac{D+1}{D}I_i,
  \qquad
  J_\ell=\frac{D+1}{D}I_\ell
  =\frac{\pi(D+1)}{2D}I_i .
\end{equation}
\end{theorem}

\begin{proof}
Since $h_{X,\gamma}$ is supported in
$[0,\sqrt E]$, corollary~\ref{cor:cone-density} yields
\[
  I_i=\int_0^{\sqrt E}s\,h_{X,\gamma}(s)\dd s
  \leq\frac{C_g}{\sqrt E}\int_0^{\sqrt E}s\dd s
  =\frac{C_g}{2}\sqrt E,
\]
and similarly
\[
  I_i\geq\frac{c_g}{\sqrt E}
  \int_0^{\eta_g\sqrt E}s\dd s
  =\frac{c_g\eta_g^2}{2}\sqrt E.
\]
This proves \eqref{eq:intersection-moment}.  After identifying $\Sigma_X$
with $\QD^1(X)$ by the Hubbard--Masur map, Lemma~\ref{lem:polar}, applied to
the two one-homogeneous functions $i(\gamma,\lambda)$ and
$\ell_{q(X,\lambda)}(\gamma)$, gives the first equality in each pair in
\eqref{eq:mean-exact}.  The cone identity \eqref{eq:cone-identity} gives the
remaining equality.
\end{proof}

\begin{proof}[Proof of Theorem~\ref{thm:mean-length}]
The integral bounds and the exact identity are precisely
\eqref{eq:intersection-moment} and the second formula in
\eqref{eq:mean-exact}.  For sufficiently short $\gamma$, Maskit's comparison
\eqref{eq:maskit} gives $E\asymp_g\ell_X(\gamma)$.  Dividing $J_\ell$ by the
total mass $\Lambda_g$ therefore gives
\begin{equation}\label{eq:mean-scale}
  \frac1{\Lambda_g}\int_{\QD^1(X)}\ell_q(\gamma)\dd\nu_X^1(q)
  \asymp_g\sqrt E\asymp_g\sqrt{\ell_X(\gamma)}.
\end{equation}
\end{proof}

\section{The bound of flat length of a simple closed curve}\label{Bound of curve}

This section proves Theorem~\ref{thm:systole}.  The constant $\tau_0$ below is the
extremal-length threshold for the thick--thin decomposition; it is distinct
from the hyperbolic length $\eps$ of the systole. 
Note that if $\Ext_X(\alpha)\leq\tau_0$, then Maskit's comparison gives
$\ell_X(\alpha)\leq\pi\Ext_X(\alpha)\leq\pi\tau_0$.

\subsection{The thick--thin decomposition and the area alternative}
\label{subsec:emr-thick-thin}

Fix $\tau_0>0$, small enough for the estimates in
\cite[Sections~3.2--3.4]{emr} stated below to apply and small enough that curves of
extremal length at most $\tau_0$ are pairwise disjoint.  For $(X,q)$, put
\[
  \mathcal S_q=\{\alpha:\Ext_X(\alpha)\leq\tau_0\}.
\]
The components of $S\setminus\mathcal S_q$ are the \emph{thick subsurfaces}.
Each thick subsurface $Q$ has a smallest representative with $q$-geodesic
boundary, disjoint from the interiors of the flat cylinders associated with
its boundary curves.  We use this representative and define
\[
  s_Q=\size_q(Q)=\operatorname{diam}_q(Q).
\]
Fo details ee \cite[Section~3.4]{emr}.  The basic length comparison is Rafi's theorem,
stated as follows in \cite[Theorem~3.3]{emr}.

\begin{theorem}[\cite{emr}, Theorem~3.3]
\label{thm:emr-thick-comparison}
For every essential closed curve $\beta$ in a thick subsurface $Q$,
\[
  \ell_X(\beta)
  \asymp_g\sqrt{\Ext_X(\beta)}
  \asymp_g\frac{\ell_q(\beta)}{s_Q}.
\]
The statement is local to $Q$; different thick subsurfaces can have different
sizes.
\end{theorem}

For $\alpha\in\mathcal S_q$, let $F_\alpha$ be its maximal flat cylinder,
allowed to be degenerate.  If $l_\alpha=\ell_q(\alpha)$ and $h_\alpha$ is the
height of $F_\alpha$, then
\begin{equation}
\label{eq:flat-cylinder}
  \Mod_X(F_\alpha)=\frac{h_\alpha}{l_\alpha},
  \qquad
  \Area_q(F_\alpha)=l_\alpha h_\alpha
  =l_\alpha^2\Mod_X(F_\alpha).
\end{equation}
The thick representatives and these cylinders cover $X$ up to common
boundaries of area zero. 

\begin{lemma}[Area restriction]
\label{lem:area-alternative}
There is a constant $d_g>0$ such that, for every unit-area $(X,q)$ with
$\mathcal S_q\neq\varnothing$, one of the following holds:
\begin{enumerate}[label=\textup{(\alph*)},leftmargin=2.5em]
  \item some thick subsurface $Q$ satisfies $s_Q\geq d_g$;
  \item some short curve $\alpha$ satisfies
  $\Area_q(F_\alpha)\geq(5g-5)^{-1}$.
\end{enumerate}
\end{lemma}

\begin{proof}
Rafi's thick--thin area estimate \cite[Theorem~4]{rafi-thickthin} gives
\begin{equation}
\label{eq:thick-area}
  \Area_q(Q)\leq K_g s_Q^2
\end{equation}
for some $K_g$.  There are at most $2g-2$ thick subsurfaces
and at most $3g-3$ short curves, hence at most $5g-5$ pieces.  The area
decomposition and \eqref{eq:flat-cylinder} give
\[
\sum_Q K_g s_Q^2+\sum_{\alpha\in\mathcal S_q}\Area_q(F_\alpha) = 1.
\]
Thus one summand is at least $(5g-5)^{-1}$.  If it is a thick-piece summand,
then $s_Q\geq(K_g(5g-5))^{-1/2}=:d_g$; otherwise (b) holds.
\end{proof}

A degenerate thick representative can have zero area
\cite[Example~3.4]{emr}, so there is no positive lower bound for $\Area_q(Q)$.

\subsection{Expanding annuli and the local size comparison}

Let $\alpha\in\mathcal S_q$, and let $\alpha_E,\alpha_G$ be the two boundary
curves of $F_\alpha$.  Denote by $E_\alpha$ and $G_\alpha$ the maximal
embedded regular annuli with inner boundaries $\alpha_E$ and $\alpha_G$,
respectively.  Write
\[
  l=\ell_q(\alpha),
\]
and let $e$, $f$, and $g$ be the boundary distances of $E_\alpha$,
$F_\alpha$, and $G_\alpha$, respectively.  Define
$\Log(t)=\max\{\log t,1\}$.  EMR's equation~(6) compares the expanding moduli
with $\Log(e/l)$ and $\Log(g/l)$ in the large-parameter regime, while
$\Mod_X(F_\alpha)=f/l$ \cite[Section~3.2]{emr}.  We use only the consequence
\begin{equation}
\label{eq:large-expanding-modulus}
  \log(e/l)\lesssim_g\Mod_X(E_\alpha)
  \quad\text{when }e/l\text{ is larger than a fixed constant},
\end{equation}
and its analogue for $G_\alpha$.  The annuli $E_\alpha,F_\alpha,G_\alpha$ may
overlap \cite[Example~3.4]{emr}; the following lemma gives comparision between these quantities.
\begin{lemma}[\cite{emr}, Lemma~3.5]
\label{lem:emr-size-radius}
Let $Q$ be a thick subsurface, let $\alpha$ be a boundary component of $Q$,
and let $E_\alpha$ be the expanding annulus in one direction of $Q$.  Then:
\begin{enumerate}[label=\textup{(\roman*)},leftmargin=2.5em]
  \item $l\leq2s_Q$;
  \item $e\leq s_Q$;
  \item $\max(e,f,g)\geq l$;
  \item $e+l\asymp_g s_Q$;
  \item if $\Mod_X(E_\alpha)\succ_g1$, then $e\asymp_g s_Q$.
\end{enumerate}
\end{lemma}

\begin{proof}
This is \cite[Lemma~3.5]{emr}.  Parts (i) and (ii) follow from the diameter
definition and maximality.  The upper bound in (iv) follows from (i)--(ii);
the lower bound uses the essential curve associated with a self-intersection
of the outer boundary of $E_\alpha$, with a separate argument for pairs of
pants.  Part (v) follows from (iv) and the large-modulus hypothesis.
\end{proof}

For every individual embedded annulus $A$ with core class $\alpha$,
\eqref{eq:extremal-annulus} and Maskit's comparison give
\begin{equation}
\label{eq:single-annulus-bound}
  \Mod_X(A)\leq\frac1{\Ext_X(\alpha)}
  \leq\frac{\pi}{\ell_X(\alpha)}.
\end{equation}
In particular, this applies separately to $E_\alpha,F_\alpha,G_\alpha$,
without any assertion about a sum of their moduli.

\begin{lemma}[Local size comparison]
\label{lem:local-size}
There are $c_g,C_g>0$ such that if $\alpha\in\mathcal S_q$ is a boundary
curve of a thick subsurface $Q$, $E_\alpha$ points toward $Q$, and
$u=\ell_X(\alpha)$, then
\begin{equation}
\label{eq:local-size}
 \ell_q(\alpha)\geq  c_g s_Qe^{-C_g/u}.
\end{equation}
\end{lemma}

\begin{proof}
 Lemma~\ref{lem:emr-size-radius}(iv) provides $a_g>0$ such that $a_g s_Q\leq e+l$.  Choose a fixed large
$R_g\geq1$ for which \eqref{eq:large-expanding-modulus} applies.

If $e/l\leq R_g$, then
\[
  a_g s_Q\leq e+l\leq(R_g+1)l,
\]
which gives a linear lower bound. 

 If $e/l>R_g$, then
\eqref{eq:large-expanding-modulus} and \eqref{eq:single-annulus-bound} give
\[
  \log(e/l)\leq A_g\Mod_X(E_\alpha)\leq A_g\pi/u.
\]
Since $u\leq\pi\tau_0$ by Maskit's lower bound, additive genus constants can be
absorbed into $C_g/u$.  Moreover,
$a_g s_Q\leq(e/l+1)l\leq(1+1/R_g)(e/l)l$.  Exponentiating proves the second case,
and decreasing $c_g$ and enlarging $C_g$ combines the two cases.
\end{proof}

\subsection{The lower bound on the systole slice}
Now we can prove the lower bound of Theorem \ref{thm:systole} and Corollary \ref{bound of m}.
\begin{proposition}
\label{prop:two-parameter-lower}
For every sufficiently small $\eps>0$, the following holds.  Suppose that
$\ell_X(\gamma)=\eps$ and that every essential simple closed curve
$\beta\not\simeq\gamma$ with $i(\beta,\gamma)=0$ has
$\ell_X(\beta)\geq\eta>0$.  Then for every $q\in\QD^1(X)$,
\begin{equation}
\label{eq:two-parameter-lower}
  \ell_q(\gamma)\geq
  a_g\exp\!\left[-b_g\left(\frac1\eps+\frac1\eta\right)\right],
\end{equation}
where $a_g,b_g>0$ depend only on $g$.
\end{proposition}

\begin{proof}
Choose $\eps_*>0$ with $\eps_*e^{\eps_*}\leq\tau_0$.  If $\eps\leq\eps_*$,
Maskit's upper bound gives $\Ext_X(\gamma)\leq\tau_0$, so
$\gamma\in\mathcal S_q$.  All other curves occurring in $\mathcal S_q$ are
disjoint from, and not homotopic to, $\gamma$; their hyperbolic lengths are
therefore at least $\eta$.

Apply Lemma~\ref{lem:area-alternative}.  If the selected cylinder in case (b)
is $F_\gamma$ itself, then \eqref{eq:flat-cylinder} and
\eqref{eq:single-annulus-bound} give
\[
  \frac1{5g-5}\leq\Area_q(F_\gamma)
  =\ell_q(\gamma)^2\Mod_X(F_\gamma)
  \leq\ell_q(\gamma)^2\frac{\pi}{\eps}.
\]
Hence $\ell_q(\gamma)\geq((5g-5)\pi)^{-1/2}\sqrt\eps$, which is stronger than
\eqref{eq:two-parameter-lower} after adjusting the constants.  No size chain
is needed in this case.

Otherwise, form the incidence graph whose vertices are the thick pieces and
the short-curve cylinders, with an edge for each incidence.  This graph is
connected.  Choose a simple path from $F_\gamma$ to the piece with area restriction selected by
Lemma~\ref{lem:area-alternative}.  Label its successive cylinders by
$F_{\alpha_1},\dots,F_{\alpha_k}$, with $\alpha_1=\gamma$, and write
\[
  l_j=\ell_q(\alpha_j),\qquad u_j=\ell_X(\alpha_j).
\]
Let $Q_j$ be the thick piece between $F_{\alpha_j}$ and $F_{\alpha_{j+1}}$.
Applying Lemma~\ref{lem:local-size} to $\alpha_j$ in the direction of $Q_j$,
and Lemma~\ref{lem:emr-size-radius}(i) to $\alpha_{j+1}$, gives
\begin{equation}
\label{eq:size-step}
  l_j\geq c_g s_{Q_j}e^{-C_g/u_j}
  \geq\frac{c_g}{2}e^{-C_g/u_j}l_{j+1}
  \qquad(1\leq j<k).
\end{equation}

If the endpoint is a selected thick piece $Q_k$ following $F_{\alpha_k}$, the
local estimate at $\alpha_k$ and $s_{Q_k}\geq d_g$ give
\[
  l_k\geq c_gd_ge^{-C_g/u_k}.
\]
If the endpoint is a selected cylinder $F_{\alpha_k}$ with $k>1$, its area
bound and \eqref{eq:single-annulus-bound} instead give
\[
  l_k^2\geq\frac{u_k}{(5g-5)\pi}.
\]
Iterating \eqref{eq:size-step} and using
$\sqrt t\geq c_0e^{-1/t}$ for $t>0$ in the second case, we obtain in either
case
\[
  l_1\geq a'_g\exp\!\left(-C'_g\sum_{j=1}^k\frac1{u_j}\right),
\]
with new constants depending only on $g$.

A simple path has at most $5g-6$ edges and at most $3g-3$ cylinder vertices.
Since $u_1=\eps$ and $u_j\geq\eta$ for $j\geq2$,
\[
  \sum_{j=1}^k\frac1{u_j}
  \leq\frac1\eps+\frac{3g-4}{\eta}.
\]
Substituting this bound and renaming the constants proves
\eqref{eq:two-parameter-lower}.
\end{proof}
So we have the lower bound as follows
\begin{corollary}
\label{cor:two-parameter-bound}
For every sufficiently small $\eps>0$, and every $\eta>0$ with
$$\ell_X(\gamma)=\eps,\qquad s_\perp(X,\gamma)\geq\eta,$$
we have
\[
m_X(\gamma)\geq  F_{\geq}(\eps,\eta)\geq  a_g e^{-b_g(1/\eps+1/\eta)}.
\]
In particularly, 
$$f(\eps)\geq  F_{\geq}(\eps,\eps) \geq a_g e^{-2b_g(1/\eps)}.$$
\end{corollary}

\subsection{The construction of small flat length}
In this section we prove the upper bound of Theorem \ref{thm:systole} and Corollary \ref{bound of m}.
We will use the Fourier series of a quadratic differential on its annulus neighborhood defined by Jenkins--Strebel differential to
prove the exsitence of small flat length with logarithm order 
$-\frac{\pi}{\Ext_X(\gamma)}$ for an arbitrary curve with $\Ext_X(\gamma) \leq 1$.

\noindent{\textbf{Remark on related Fourier collar-decay estimates.}
Our Fourier argument is motivated by \cite{hubbard2009exponential}
and closely related to the collar-decay estimates for
holomorphic quadratic differentials with zero principal part developed by
Rupflin--Topping--Zhu
\cite[Lemma~2.2 and Remark~2.3]{RupflinToppingZhu2013} and
Rupflin--Topping \cite[Equation~(2.15)]{RupflinTopping2015}.  These works
establish exponential decay on degenerating collars.  We apply the same
mechanism on an extremal annulus to obtain the fixed-fiber upper bound for the
minimum flat length in Proposition~\ref{prop:fourier-upper}.}

\begin{proposition}
\label{prop:fourier-upper}
There is an absolute constant $A>0$ such that for every closed Riemann
surface $X$ of genus $g\geq2$ and every essential simple closed curve
$\gamma$ with $E=\Ext_X(\gamma)\leq1$, there exists $q\in\QD^1(X)$ satisfying
\begin{equation}
\label{eq:fourier-upper}
  \ell_q(\gamma)\leq A e^{-\pi/(2E)}.
\end{equation}
In particular, $m_X(\gamma)$ and $F_{\geq}(\eps,\eta)$ satisfy the same bound.  
\end{proposition}

\begin{proof}
The Jenkins--Strebel theorem provides an embedded extremal annulus with core
class $\gamma$ and modulus $M=1/E$.  Use a conformal coordinate
\[
  z=x+iy,\qquad x\in\mathbb R/\mathbb Z,\qquad -M/2<y<M/2,
\]
so that the circumference is $1$.  

Every $q\in\QD(X)$ restricts to $q=\phi(z)\,dz^2$ on this annulus, where
$\phi$ is $1$-periodic and holomorphic.  Write
\[
  \phi(z)=\sum_{n\in\mathbb Z}a_n(q)e^{2\pi inz}.
\]
The coefficient $a_0$ is a complex-linear functional on $\QD(X)$.  Since
$\dim_{\mathbb C}\QD(X)=3g-3>1$, there is a nonzero $q\in\ker a_0$.  Scale it
to have area one.  In particular,
\begin{equation}
\label{eq:fourier-area}
  \int_{-M/2}^{M/2}\int_0^1|\phi(x+iy)|\dd x\dd y\leq1.
\end{equation}

For fixed $y$, the Fourier integral formula gives
\[
  |a_n|e^{-2\pi ny}
  =\left|\int_0^1\phi(x+iy)e^{-2\pi inx}\dd x\right|
  \leq\int_0^1|\phi(x+iy)|\dd x.
\]
Integrating in $y$ and using \eqref{eq:fourier-area} yields, for $n\neq0$,
\begin{equation}
\label{eq:fourier-coefficient}
  |a_n|\frac{\sinh(\pi|n|M)}{\pi|n|}\leq1.
\end{equation}
Because $a_0=0$, on the middle circle $y=0$ we therefore have
\[
  \sup_x|\phi(x)|
  \leq2\pi\sum_{n=1}^{\infty}\frac{n}{\sinh(\pi nM)}.
\]
Since $M\geq1$, there is an absolute $C>0$ such that
$\sinh(\pi nM)\geq C^{-1}e^{\pi nM}$ and
$\sum_{n\geq1}ne^{-\pi nM}\leq C e^{-\pi M}$.  Consequently,
\[
  \sup_x|\phi(x)|\leq C'e^{-\pi M}
\]
with $C'$ absolute. The middle circle represents $\gamma$, so its length is at least the
$q$-geodesic length, we have
\[
  \ell_q(\gamma)
  \leq\int_0^1\sqrt{|\phi(x)|}\dd x
  \leq\sqrt{C'}e^{-\pi M/2}
  =Ae^{-\pi/(2E)}.
\]
This proves \eqref{eq:fourier-upper}.
\end{proof}
This proposition is ture for every $X$, so we have
\begin{corollary}
\label{cor:short-fixed-upper}
For every sufficiently small $\eps>0$, if $\ell_X(\gamma)=\eps$, then
\[
  m_X(\gamma)\leq e^{-\pi/(8\eps)}.
\]
\end{corollary}

\begin{proof}
For small $\eps$, Maskit's comparison gives $E\leq\eps e^\eps\leq2\eps$ and
$E\leq1$.  Proposition~\ref{prop:fourier-upper} therefore supplies $q$ with
\[
  \ell_q(\gamma)\leq Ae^{-\pi/(4\eps)}
  \leq e^{-\pi/(8\eps)},
\]
where the last inequality holds after decreasing the allowed range of $\eps$.
\end{proof}
Since both $F_{\geq}(\eps,\eta)$ and $f(\eps)$ are less than $m_X(\gamma)$ when $\ell_X(\gamma)=\eps$, Corollary \ref{cor:short-fixed-upper} gives the upper bound in Theorem \ref{thm:systole}.

\subsection*{Tool use}
We use AI for proof examination, typesetting and grammar.

\bibliographystyle{plain}

\bibliography{flat-length-references}

\end{document}